\documentclass[11pt,reqno,letterpaper]{amsart}
\usepackage[T1]{fontenc}
\usepackage{lmodern,amssymb,mathtools,microtype}
\usepackage[letterpaper,textwidth=6.04in,textheight=8.68in,
  hcentering,top=1.12in,headheight=14pt,headsep=22pt,footskip=29pt]{geometry}
\usepackage{xcolor}
\definecolor{linkblue}{HTML}{155371}
\usepackage[unicode=true,colorlinks=true,allcolors=linkblue,
  bookmarksopen=true,bookmarksnumbered=true,
  pdftitle={Effective boundedness of Fano varieties from global F-signature},
  pdfauthor={Hongyu Luo},
  pdfsubject={Global F-regularity, anticanonical linear systems and boundedness}]{hyperref}
\allowdisplaybreaks[1]
\newtheorem{mainthm}{Theorem}

\newtheorem{maincor}[mainthm]{Corollary}
\newtheorem{proposition}{Proposition}[section]
\newtheorem{lemma}[proposition]{Lemma}
\numberwithin{equation}{section}
\newcommand{\Q}{\mathbb{Q}}
\newcommand{\Z}{\mathbb{Z}}
\newcommand{\PP}{\mathbb{P}}
\newcommand{\OO}{\mathcal{O}}
\newcommand{\mm}{\mathfrak{m}}
\newcommand{\nn}{\mathfrak{n}}
\newcommand{\af}{\alpha_F}
\newcommand{\ordbar}{\overline{\operatorname{ord}}}

\DeclareMathOperator{\ord}{ord}
\DeclareMathOperator{\fpt}{fpt}
\DeclareMathOperator{\Supp}{Supp}
\DeclareMathOperator{\Hom}{Hom}
\DeclareMathOperator{\Spec}{Spec}
\DeclareMathOperator{\Proj}{Proj}
\DeclareMathOperator{\lcm}{lcm}
\DeclareMathOperator{\frk}{frk}
\DeclareMathOperator{\divis}{div}
\newcommand{\stacktag}[1]{\href{https://stacks.math.columbia.edu/tag/#1}{#1}}
\newcommand{\arxiv}[1]{\href{https://arxiv.org/abs/#1}{arXiv:#1}}
\newcommand{\doi}[1]{\href{https://doi.org/#1}{doi:#1}}

\title[Effective boundedness from global $F$-signature]
  {Effective boundedness of Fano varieties\\ from global $F$-signature}
\author{Hongyu Luo}
\address{Department of Mathematics, The University of Alabama,
  Tuscaloosa, AL 35487, USA}
\email{hluo13@crimson.ua.edu}
\date{December 17, 2026}


\begin{document}
\begin{abstract}
Let $X$ be a globally $F$-regular $\Q$-Fano variety over an algebraically
closed field of positive characteristic. For a closed point $x\in X$,
let $m_x$ be the least positive integer $m$ for which some member of
$|-mK_X|$ avoids $x$. We prove that $m_xs(X)\leq 1$, where $s(X)$
denotes the global $F$-signature. As a consequence, globally
$F$-regular $\Q$-Fano varieties of fixed dimension with $s(X)$
bounded away from zero form a bounded family over $\Z$. We give
an explicit very ample multiple of $-K_X$ and a bound on its degree,
both independent of the characteristic. This answers a question of
Pande about the global $F$-alpha invariant and anticanonical volume.
\end{abstract}
\maketitle

\section{Introduction}\label{sec:intro}

Jiang proved that complex $\Q$-Fano varieties of fixed dimension form
a bounded family if their alpha invariants and anticanonical volumes
are bounded away from zero \cite[Theorem~1.3]{Jia}. In positive
characteristic, Pande introduced a Frobenius analogue of Tian's alpha
invariant and asked whether the same boundedness statement holds for
globally $F$-regular $\Q$-Fano varieties \cite[Question~6.11]{Pan}.
We answer this question by bounding the least $m$ for which a
divisor in $|-mK_X|$ can avoid a prescribed point.

Throughout, $k$ is an algebraically closed field of characteristic
$p>0$. A $\Q$-Fano variety is a normal projective variety $X$ with
$-K_X$ ample and $\Q$-Cartier. We write $s(X)$ and $\af(X)$ for
Pande's global $F$-signature and global $F$-alpha invariant \cite{Pan}, respectively.
Both are normalized with respect to $-K_X$.

\begin{mainthm}\label{thm:main}
Let $X$ be a globally $F$-regular $\Q$-Fano variety of dimension $d\geq1$.
For each closed point $x\in X$, set
\[
  m_x=\min\{m\geq1\mid \text{there exists }D\in|-mK_X|
                              \text{ with }x\notin\Supp D\}.
\]
Then $m_x\,s(X)\leq1$ for every closed point $x\in X$.
\end{mainthm}

If $s(X)\geq c>0$, then every $m_x$ is at most $\lfloor 1/c\rfloor$.
Taking a common multiple of these integers gives a uniformly basepoint-free
anticanonical linear system.

\begin{maincor}[Boundedness from global $F$-signature]\label{cor:signature}
Fix an integer $d\geq1$ and a real number $c>0$. The globally
$F$-regular $\Q$-Fano varieties $X$ of dimension $d$ satisfying
$s(X)\geq c$ form a bounded family over $\Z$.

More precisely, put $N=\lcm\{1,\ldots,\max\{1,\lfloor 1/c\rfloor\}\}$.
Then $-NK_X$ is Cartier and globally generated, $-dNK_X$ is very
ample, and
\[
  2^d(d+1)!\,c\leq(-K_X)^d\leq\frac{d!}{c^d},
  \qquad
  (-dNK_X)^d\leq(dN)^d\,\frac{d!}{c^d}.
\]
\end{maincor}

Here boundedness over $\Z$ means that there is a projective morphism
$\mathcal X\to T$, with $T$ of finite type over $\Spec\Z$, such that
every $X$ in the family is isomorphic to $\mathcal X\times_T\Spec k$
for some morphism $\Spec k\to T$. Both $k$ and $p$ may vary.

Pande's estimates \cite[Theorem~5.6 and Corollary~5.8]{Pan} give
\begin{equation}\label{eq:pande}
 \frac{2\af(X)^{d+1}(-K_X)^d}{(d+1)!}
       \leq s(X) \leq \frac{(-K_X)^d}{2^d(d+1)!}.
\end{equation}
The lower bound gives an affirmative answer to Pande's question.

\begin{maincor}[Pande's question]\label{cor:pande}
Fix an integer $d\geq1$ and real numbers $a,v>0$. The globally
$F$-regular $\Q$-Fano varieties $X$ of dimension $d$ satisfying
\[
                  \af(X)\geq a,\qquad (-K_X)^d\geq v
\]
are bounded over $\Z$. The bounds in Corollary~\ref{cor:signature}
hold with $c=2a^{d+1}v/(d+1)!$.
\end{maincor}

Conversely, $s(X)\geq c$ implies $\af(X)\geq c$ by
Proposition~\ref{prop:comparison} and $(-K_X)^d\geq 2^d(d+1)!\,c$
by \eqref{eq:pande}. Thus in fixed dimension the two sets of lower
bounds are quantitatively equivalent.

Theorem~\ref{thm:main} controls the local Cartier index of $K_X$.
Indeed, a member of $|-m_xK_X|$ that avoids $x$ makes $m_xK_X$
principal near $x$. Thus the local index divides $m_x$ and is at most
$1/s(X)$. For comparison, Carvajal-Rojas
\cite[Corollary~5.1]{CR} bounds the order of any torsion class in the
local divisor class group by $1/s(\OO_{X,x})$.

\subsection*{Idea of the proof}
We work with the full anticanonical ring. Choose a section $f$ of
degree $m_x$ whose divisor avoids $x$. The key observation is that
$f^n$ has order exactly $n$ at the vertex for every $n\geq1$.
Indeed, a product of $n+1$ sections of positive degrees summing to
$nm_x$ must have a factor of degree less than $m_x$. The divisor of
that factor contains $x$. Dividing the product by $f^n$ therefore
gives a rational function which is regular near $x$ and vanishes at $x$. A sum of such products
cannot equal $f^n$.

The local inequality of Luo and Polstra \cite[Corollary~4.7]{LP}
now gives $s(X)\leq\fpt(f)$. To bound the threshold from above,
we pass to a Veronese subring corresponding to a Cartier multiple
of $-K_X$. Frobenius duality then gives $m_x\fpt(f)\leq1$.
The passage to the Veronese subring uses only the grading and works
even when $p$ divides the Cartier index of $K_X$.

\medskip
\noindent\textbf{AI disclosure.} GenAI was only used for editorial assistance in preparing and auditing
this manuscript. All mathematical content was developed by the author, who takes full responsibility
for the content and correctness of the paper.

\section{Section rings and numerical comparisons}\label{sec:prelim}

\subsection{Local invariants}
Let $(R,\mm)$ be an $F$-finite local domain of dimension $d$ with
perfect residue field. Write $q=p^e$. The $e$th splitting ideal is
\[
 I_e(R)=\{z\in R\mid\varphi(F^e_*z)\in\mm
                    \text{ for every }\varphi\in\Hom_R(F^e_*R,R)\}.
\]
Thus $z\notin I_e(R)$ precisely when the map $R\to F^e_*R$ sending
$1$ to $F^e_*z$ splits. By \cite[Proposition~4.5 and Theorem~4.9]{Tuc},
the $F$-signature of $R$ is
\[
 s(R)=\lim_{e\to\infty}\frac{\frk_R(F^e_*R)}{q^d}
       =\lim_{e\to\infty}\frac{\ell_R(R/I_e(R))}{q^d},
\]
where $\frk_R$ denotes the largest rank of a free direct summand.
We have $0\leq s(R)\leq1$, with $s(R)>0$ precisely when $R$ is
strongly $F$-regular \cite{AL}.

Suppose that $R$ is strongly $F$-regular. For $0\ne f\in\mm$, write
\[
 \nu_e^R(f)=\max\{a\in\Z_{\geq0}\mid f^a\notin I_e(R)\},
 \qquad \fpt_R(f)=\lim_{e\to\infty}\frac{\nu_e^R(f)}{q}.
\]
Set $\ord_\mm(f)=\max\{j\mid f\in\mm^j\}$ and
$\ordbar_\mm(f)=\lim_{n\to\infty}\ord_\mm(f^n)/n$.
The inequality of Luo and Polstra \cite[Corollary~4.7]{LP} reads
\begin{equation}\label{eq:lp}
       s(R)\leq\ordbar_\mm(f)\,\fpt_R(f)
                         \qquad (0\ne f\in\mm).
\end{equation}

\subsection{Global invariants}
A normal projective variety $X$ is globally $F$-regular if, for every
effective Weil divisor $D$, the natural map
$\OO_X\to F^e_*\OO_X(D)$ splits for some $e>0$. For any Weil divisor
$D$ we write $H^i(X,D)=H^i(X,\OO_X(D))$, where $\OO_X(D)$ is the
associated rank-one reflexive sheaf.

Let $X$ be globally $F$-regular of dimension $d\geq1$ and let $L$ be
an ample $\Q$-Cartier integral Weil divisor. Set
\[
 S_L=\bigoplus_{j\geq0}H^0(X,jL),\qquad
 \mm_L=(S_L)_+,\qquad R_L=(S_L)_{\mm_L}.
\]
Choose $h\geq1$ such that $H=hL$ is Cartier. The section ring $S_H$
is the $h$th Veronese subring of $S_L$, with $(S_H)_j=(S_L)_{hj}$.
For $0\leq i<h$, the terms of degree congruent to $i$ modulo $h$ form
the section module of $\OO_X(iL)$ with respect to $H$. These modules
are finite over $S_H$, so $S_L$ is finite over $S_H$. In particular,
$R_L$ is an $F$-finite local domain of dimension $d+1$.

Following \cite[Definitions~2.28 and~3.4]{Pan}, we set
$s(X;L)=s(R_L)$ and
\begin{equation}\label{eq:defs}
 \af(X;H)=\inf_{\substack{j\geq1\\0\ne g\in(S_H)_j}}
              j\,\fpt_{R_H}(g),\qquad
 \af(X;L)=h\,\af(X;H).
\end{equation}
Pande's transformation rules \cite[Theorem~2.29 and Proposition~4.10]{Pan}
ensure that $\af(X;L)$ is independent of $h$ and give, for every integer $t\geq1$,
\begin{equation}\label{eq:scale}
        s(X;L)=t\,s(X;tL),\qquad
        \af(X;L)=t\,\af(X;tL).
\end{equation}
By Smith's criterion \cite[Theorem~3.10]{Smi}, $R_H$ is strongly
$F$-regular. Hence $s(R_L)>0$, so $R_L$ is strongly $F$-regular
as well. Let $s(X) = s(X;-K_X)$, $\af(X) = \af(X;-K_X)$, when $X$ is a $\Q$-Fano vareity \cite[Definitions~5.2--5.3 and Remark~5.4]{Pan}.

\begin{proposition}\label{prop:comparison}
For $X$ and $L$ as above and every closed point $x\in X$, we have
\begin{align}
 \frac{L^d\af(X;L)^{d+1}}{(d+1)!}
       &\leq s(X;L)\leq \af(X;L), \label{eq:sandwich}\\
 \frac{L^d\af(X;L)^d}{d!}
       &\leq s(\OO_{X,x})\leq 1. \label{eq:local}
\end{align}
\end{proposition}

\begin{proof}
Since $H^d=h^dL^d$, it suffices to prove both
assertions for $H$ by \eqref{eq:scale}. The lower bound in \eqref{eq:sandwich} is
\cite[Theorem~4.6]{Pan}. For the upper bound, let $0\ne g\in(S_H)_j$
with $j>0$. We have $\ord_{\mm_HR_H}(g^n)\leq nj$ for all $n\geq1$.
Consequently
$\ordbar_{\mm_HR_H}(g)\leq j$. Applying \eqref{eq:lp} and taking the
infimum in \eqref{eq:defs} gives $s(X;H)\leq\af(X;H)$.

For \eqref{eq:local}, set $j_e=\lfloor(q-1)\af(X;H)\rfloor$.
By \cite[Theorem~3.8(2)]{Pan}, every nonzero section in $H^0(X,j_eH)$
defines a split map $\OO_X\to F^e_*\OO_X(j_eH)$. The description of
trivial summands in \cite[proof of Lemma~4.6]{LeePan} shows that
$\OO_X^{\oplus h^0(X,j_eH)}$ is a direct summand of $F^e_*\OO_X(j_eH)$.
Taking stalks at $x$ and trivializing $\OO_X(j_eH)$ there gives
\[
 h^0(X,j_eH)\leq\frk_{\OO_{X,x}}(F^e_*\OO_{X,x})\leq q^d.
\]
Since $j_e/q\to\af(X;H)$, dividing by $q^d$ and applying asymptotic
Riemann--Roch as $e\to\infty$ yields \eqref{eq:local}.
\end{proof}

\section{Anticanonical linear systems and boundedness}\label{sec:point}

Let $X$ be a globally $F$-regular $\Q$-Fano variety of dimension $d\geq1$.
Put $L=-K_X$ and fix $h\geq1$ such that
$H=hL$ is Cartier. Viewing $0\ne u\in(S_L)_j$ as a rational
function, we write $D_u=\divis(u)+jL$ for its effective divisor.
Then $D_{uv}=D_u+D_v$. For each closed point $x\in X$, the integer
$m_x$ in Theorem~\ref{thm:main} exists since some multiple of $L$
is very ample.

\begin{lemma}\label{lem:order}
Let $m=m_x$ and choose $0\ne f\in(S_L)_m$ with $x\notin\Supp D_f$.
For $\nn=\mm_LR_L$ we have $\ord_{\nn}(f^n)=n$ for every $n\geq1$.
In particular, $\ordbar_{\nn}(f)=1$.
\end{lemma}

\begin{proof}
We have $f^n\in\nn^n$. If $f^n\in\nn^{n+1}$, then
$vf^n\in\mm_L^{n+1}$ for some $v\in S_L\setminus\mm_L$.
Taking the component of degree $nm$ and dividing by the nonzero
constant term of $v$ gives $f^n\in\mm_L^{n+1}$ in $S_L$.
We can therefore write
\[
  f^n=\sum_j u_{j,1}\cdots u_{j,n+1},\qquad
  \sum_{i=1}^{n+1}\deg u_{j,i}=nm
\]
with each $u_{j,i}$ nonzero, homogeneous and of positive degree.

Dividing by $f^n$ in $k(X)$ gives $\sum_j r_j=1$, where
\[
  r_j=\frac{u_{j,1}\cdots u_{j,n+1}}{f^n},\qquad
  \divis(r_j)=\sum_{i=1}^{n+1}D_{u_{j,i}}-nD_f.
\]
Since $x\notin\Supp D_f$, each $\divis(r_j)$ is effective near $x$.
Normality gives $r_j\in\OO_{X,x}$ for every $j$. As their sum is $1$,
at least one $r_j$ is a unit. For this $j$, every $D_{u_{j,i}}$
avoids $x$. By minimality of $m$, each $\deg u_{j,i}$ is at least $m$.
Their sum is then at least $(n+1)m$, a contradiction.
\end{proof}

\begin{lemma}\label{lem:veronese}
If $0\ne f\in(S_L)_m$ with $m>0$, then $f^h\in(S_H)_m$ and
\[
                   \fpt_{R_L}(f)\leq h\,\fpt_{R_H}(f^h).
\]
\end{lemma}

\begin{proof}
The projection onto the components of degree divisible by $h$ is
an $S_H$-linear retraction $S_L\to S_H$. For every homogeneous element
$u$ of positive degree in $S_L$, we have $u^h\in\mm_H$. Thus
$\sqrt{\mm_HS_L}=\mm_L$, so $\mm_L$ is the unique maximal ideal above
$\mm_H$. Finiteness of $S_L$ over $S_H$ gives
$(S_H\setminus\mm_H)^{-1}S_L=R_L$. Localizing the projection therefore
gives an $R_H$-linear retraction $\rho:R_L\to R_H$.

For $z\in R_H$, suppose that $\varphi:F^e_*R_L\to R_L$ is $R_L$-linear
and $\varphi(F^e_*z)=1$. The composite
\[
     F^e_*R_H\hookrightarrow F^e_*R_L
         \xrightarrow{\ \varphi\ } R_L\xrightarrow{\ \rho\ }R_H
\]
is $R_H$-linear and sends $F^e_*z$ to $1$. Applying this to powers
of $f^h\in(S_L)_{hm}=(S_H)_m$ gives
\[
 \left\lfloor\frac{\nu_e^{R_L}(f)}{h}\right\rfloor
     =\nu_e^{R_L}(f^h)\leq\nu_e^{R_H}(f^h).
\]
Dividing by $q$ and passing to the limit proves the assertion.
\end{proof}

\filbreak
\begin{proposition}\label{prop:threshold}
For every integer $m\geq1$ and every $0\ne f\in(S_L)_m$, we have
\[
                    m\,\fpt_{R_L}(f)\leq1.
\]
\end{proposition}

\begin{proof}
Put $g=f^h\in H^0(X,mH)$. By Lemma~\ref{lem:veronese} it suffices
to show that $hm\,\fpt_{R_H}(g)\leq1$.
Set $a_e=\nu_e^{R_H}(g)$. Since $g^{a_e}\notin I_e(R_H)$, the cone
correspondence \cite[Lemma~2.7 and Remark~2.14]{Pan} gives a splitting
of the map
\[
  \OO_X\longrightarrow F^e_*\OO_X(a_emH),\qquad
  1\longmapsto F^e_*(g^{a_e}).
\]
In particular, there is a nonzero map $F^e_*\OO_X(a_emH)\to\OO_X$.
By Frobenius duality \cite[Equation~(2.2)]{Pan}, this implies
\[
  0\ne H^0\bigl(X,(1-q)K_X-a_emH\bigr)
        = H^0\bigl(X,(q-1-hma_e)L\bigr).
\]
A negative multiple of $L$ has negative intersection with $L^{d-1}$
and hence cannot be linearly equivalent to an effective divisor.
It follows that $hma_e\leq q-1$. Dividing by $q$ and letting
$e\to\infty$ proves the desired inequality.
\end{proof}

\begin{proof}[Proof of Theorem~\ref{thm:main}]
Fix a closed point $x\in X$ and choose $0\ne f\in(S_L)_{m_x}$ whose
divisor avoids $x$. By Lemma~\ref{lem:order}, $\ordbar_{\mm_LR_L}(f)=1$.
Applying \eqref{eq:lp} and Proposition~\ref{prop:threshold} gives
\[
      s(X)=s(R_L)\leq\fpt_{R_L}(f)\leq\frac{1}{m_x}.
      \qedhere
\]
\end{proof}

\begin{lemma}\label{lem:embedding}
Let $X$ and $L$ be as above.
\begin{enumerate}
\item If $u$ is a positive integer divisible by $m_x$ for every closed
point $x\in X$, then $uL$ is Cartier and globally generated.
\item If $A$ is an ample globally generated Cartier divisor on $X$,
then $S_{dA}$ is generated in degree one and $dA$ is very ample.
\end{enumerate}
\end{lemma}

\begin{proof}
For (1), fix $x$, write $u=am_x$ and choose $f$ as in
Lemma~\ref{lem:order}. Since $\divis(f^a)+uL=aD_f$, the rational
function $f^a$ is a global section of $\OO_X(uL)$. On the open
neighborhood $U=X\setminus\Supp D_f$ of $x$ we have
\[
      uL|_U=-\divis(f^a)|_U,\qquad
      \OO_X(uL)|_U=f^a\OO_U.
\]
Thus $uL$ is Cartier on $U$ and a global section generates its sheaf
there. These open sets cover $X$.

For (2), let $g:X\to\PP^r$ be the morphism defined by $|A|$. It is
finite since $A$ is ample. For $1\leq i\leq d$, the projection formula
and nef vanishing \cite[Corollary~4.3]{Smi} give
\[
 H^i\bigl(\PP^r,(g_*\OO_X)(d-i)\bigr)=H^i(X,(d-i)A)=0.
\]
For $i>d$ the same vanishing follows from the dimension of the support.
Thus $g_*\OO_X$ is $d$-regular. By Castelnuovo--Mumford regularity
\cite[Tags \stacktag{08A6} and \stacktag{08A7}]{Stacks}, the multiplication maps
\[
    H^0(X,tA)\otimes_k H^0(X,A)\longrightarrow H^0(X,(t+1)A)
\]
are surjective for $t\geq d$. Hence $H^0(X,jdA)$ is spanned by products
of a section of $dA$ with $(j-1)d$ sections of $A$, and $S_{dA}$ is generated in degree one.
Since $dA$ is ample and $X$ is projective, $X\simeq\Proj S_{dA}$
\cite[Tag \stacktag{01Q1}]{Stacks}. The surjection
$\operatorname{Sym}H^0(X,dA)\twoheadrightarrow S_{dA}$ therefore
induces a closed immersion. Thus, $dA$ is very ample.
\end{proof}

\filbreak
\begin{proof}[Proof of Corollary~\ref{cor:signature}]
Assume that $s(X)\geq c$. By Theorem~\ref{thm:main}, every $m_x$
is at most $\lfloor 1/c\rfloor$ and hence divides $N$.
Lemma~\ref{lem:embedding}(1) shows that $A=-NK_X$ is Cartier and
globally generated. Since $A$ is ample, Lemma~\ref{lem:embedding}(2)
shows that $dA$ is very ample.

Combining the upper bound for $s(X)$ in \eqref{eq:pande} with
Proposition~\ref{prop:comparison} applied to $L=-K_X$, we obtain
\[
    2^d(d+1)!\,c\leq(-K_X)^d
          \leq\frac{d!}{\af(X)^d}
          \leq\frac{d!}{s(X)^d}
          \leq\frac{d!}{c^d}.
\]
Thus the embedding defined by $|-dNK_X|$ has degree at most
$(dN)^d d!/c^d$. This bound depends only on $d$ and $c$. Since $X$
is geometrically integral, Tanaka's boundedness criterion
\cite[Proposition~5.3]{Tan} gives boundedness over $\Z$.
\end{proof}

\begin{proof}[Proof of Corollary~\ref{cor:pande}]
By \eqref{eq:pande}, the hypotheses imply
\[
   s(X)\geq\frac{2\af(X)^{d+1}(-K_X)^d}{(d+1)!}
             \geq\frac{2a^{d+1}v}{(d+1)!}.
\]
The result follows from Corollary~\ref{cor:signature}.
\end{proof}

\end{document}